\documentclass[11pt,reqno]{amsart}

\usepackage[T1]{fontenc}
\usepackage[utf8]{inputenc}
\usepackage{amsmath,amssymb,amsfonts,amsthm}
\usepackage{mathrsfs}
\usepackage{mathtools}
\usepackage{microtype}
\usepackage{enumitem}
\usepackage[a4paper,margin=30mm]{geometry}
\usepackage[hidelinks]{hyperref}

\theoremstyle{plain}

\newtheorem{theorem}{Theorem}[section]

\newtheorem{lemma}[theorem]{Lemma}

\newtheorem{proposition}[theorem]{Proposition}

\newtheorem{corollary}[theorem]{Corollary}

\theoremstyle{definition}

\newtheorem{definition}[theorem]{Definition}

\newtheorem{problem}[theorem]{Problem}

\theoremstyle{remark}

\newtheorem{remark}[theorem]{Remark}

\newcommand{\N}{\mathbb{N}}
\newcommand{\Z}{\mathbb{Z}}

\newcommand{\AD}{\operatorname{AD}}
\newcommand{\supp}{\operatorname{supp}}

\newcommand{\sS}{\mathscr{S}}
\newcommand{\sSc}{\mathscr{S}_{c}}

\newcommand{\eps}{\varepsilon}

\newcommand{\gen}[1]{\langle #1\rangle}

\newcommand{\cl}[1]{\overline{#1}}

\title[Suitable sets over Alexandroff duplicates]
{Suitable Sets in Free Abelian Topological Groups
over Alexandroff Duplicates}

\author{Fucai Lin}

\address{School of mathematics and statistics,
  Minnan Normal University, Zhangzhou 363000, P. R. China
}

\email{linfucai@mnnu.edu.cn; linfucai2008@aliyun.com}

\thanks{The authors are supported by Fujian Provincial Natural Science Foundation of China (No: 2024J02022) and the NSFC (Nos. 11571158).}



\date{}

\begin{document}


\begin{abstract}
Let $A(X)$ denote the free Abelian topological group
over a Tychonoff space $X$, and let $\sS$ be the class
of topological groups admitting a suitable set.
We prove that if $K$ is a separable compact Hausdorff
space, then $A(\AD(K))$ admits a suitable set,
where $\AD(K)$ denotes the Alexandroff duplicate of $K$.
We give an explicit construction of
a family of subsets in $A(\AD(K))$ whose union
with the identity is homeomorphic to the one-point
compactification of a discrete space.
Taking $K=\beta\N$, we obtain a non-separable compact
Hausdorff space $X$ without non-trivial convergent
sequences such that $A(X)\in\sS$, which gives a negative answer to \cite[Problem 2.1]{TKA1997}.
Moreover, $A(X)$ admits no closed suitable set.
\end{abstract}

\maketitle

\section{Introduction}

Throughout this paper, all topological spaces under
consideration are assumed to be Tychonoff.

Let $G$ be a topological group with identity element $e$.
A subset $S$ of $G$ is called a \emph{suitable set}
for $G$ if the following conditions are satisfied:
\begin{enumerate}[label=\textup{(\roman*)}]
    \item $S$ is discrete;
    \item $S\cup\{e\}$ is closed in $G$;
    \item the subgroup $\gen{S}$ generated by $S$
    is dense in $G$.
\end{enumerate}
Moreover, a suitable set which is closed in $G$ is called a
\emph{closed suitable set}. We denote by $\sS$ and $\sSc$ the classes of
topological groups admitting a suitable set and
a closed suitable set, respectively.

The systematic study of suitable sets in topological
groups is closely connected with the problem of finding
small or topologically well-behaved generating families.
Indeed, suitable sets were considered in the contexts of Galois cohomology and free profinite groups by Tate (see~\cite{Doa}) and Mel'nikov~\cite{Mel} respectively. Later Hofmann
and Morris promoted the concept of suitable set in their
well-known monograph on compact groups and in their seminal paper~\cite{HM1990}.
Thereafter many topologists studied suitable sets in topological groups,
see, for instance, ~\cite{CG-F}, \cite{CM}, \cite{DTT}, \cite{HM} and \cite{TKA1997}.
Fundamental results were obtained by Comfort et al. in~\cite{CM}
and Dikranjan et al. in~\cite{DTT} and~\cite{DTT2000}.
Many examples of topological groups with or without suitable sets were constructed in~\cite{TKA1997}.

Given a space $X$, we denote by $A(X)$ the Markov
free Abelian topological group over $X$.
We identify $X$ with its canonical image in $A(X)$.
The underlying abstract group of $A(X)$ is the free
Abelian group with basis $X$.
We use additive notation for Abelian groups and write
$0$ for the identity element.
The universal property of $A(X)$ states that every
continuous mapping
$f\colon X\longrightarrow G$
into an Abelian topological group $G$ admits a unique
continuous homomorphic extension
$\widehat f\colon A(X)\longrightarrow G.$

For every nonzero element $g\in A(X)$, there exists
a unique representation
$g=\sum_{i=1}^{k}m_i x_i$ in $A(X)$
where $x_1,\ldots,x_k$ are pairwise distinct points
of $X$ and $m_1,\ldots,m_k$ are nonzero integers.
We put
$\supp(g)=\{x_1,\ldots,x_k\}$
and
$\ell(g)=\sum_{i=1}^{k}|m_i|.$
Furthermore, we set $\supp(0)=\varnothing
\ \text{and}\ \ell(0)=0.$
For $n\in\N$, let
$A_n(X)=\{g\in A(X):\ell(g)\leq n\}.$

For general background on topological groups and free
topological groups, we refer the reader to~\cite{AT}.
The following open problem, which was posed in \cite{TKA1997}, is the motivates of this paper.

\begin{problem}\cite[Problem 2.1]{TKA1997}\label{prob:main}
Let $X$ be a non-separable compact space without
non-trivial convergent sequences.
Is it true that
$A(X)\notin\sS?$
\end{problem}

In this paper, we shall give a negative answer to
Problem~\ref{prob:main}. Indeed, our main result is the following.

\begin{theorem}\label{thm:main}
Let $K$ be a separable compact Hausdorff space.
Then
$A(\AD(K))\in\sS.$
If, in addition, $K$ is uncountable, then
$A(\AD(K))\in\sS\setminus\sSc.$
\end{theorem}

Here $\AD(K)$ denotes the Alexandroff duplicate
of $K$. As an immediate application of
Theorem~\ref{thm:main}, we obtain the following result.

\begin{theorem}\label{thm:counterexample}
There exists a non-separable compact Hausdorff
space $X$ without non-trivial convergent sequences
such that
$A(X)\in\sS\setminus\sSc.$
More precisely, the space
$X=\AD(\beta\N)$
has all these properties.
\end{theorem}

Indeed, the proof is based on the observation that the
Alexandroff duplicate of a compact space carries
a natural family of pairs of points whose differences
converge to the identity in the cofinite sense.
This phenomenon makes it possible to construct a
suitable set of uncountable cardinality even when
the underlying space contains no non-trivial
convergent sequences.

This paper is organized as follows. In Section 2, we introduce some elementary observations concerning
Alexandroff duplicates and free Abelian topological
groups which are used in
the paper. In Section 3, we mainly give a proof Theorem~\ref{thm:main}. In Section 4, mainly give a proof Theorem~\ref{thm:counterexample}, which provides a negative answer to Problem~\ref{prob:main}. In Section 5, we discuss the cardinality of suitable sets and convergent sequences in the second level in free topological Abelian groups. Finally, we analysis an obstruction to the existence of suitable sets in free Abelian topological groups.

\section{Some lemmas}
In this sections, we mainly give some elementary observations concerning
Alexandroff duplicates and free Abelian topological
groups.

\begin{definition}\label{def:duplicate}
Let $K$ be a Hausdorff space.
The \emph{Alexandroff duplicate} of $K$, denoted
by $\AD(K)$, is the set
$K\times\{0,1\}$
endowed with the topology determined by the following
conditions:
\begin{enumerate}[label=\textup{(\roman*)}]
    \item every point of $K\times\{1\}$ is isolated;
    \item a neighborhood base at $(x,0)$ consists
    of the sets
    $(U\times\{0,1\})\setminus\{(x,1)\},$
    where $U$ ranges over the open neighborhoods
    of $x$ in $K$.
\end{enumerate}
\end{definition}

For the rest of the paper, whenever $X=\AD(K)$,
we use the notation
$x_0=(x,0)$ and $x_1=(x,1)$
for $x\in K$, and put
$K_0=K\times\{0\}$
and $K_1=K\times\{1\}.$
We also write
$N(x,U)=(U\times\{0,1\})\setminus\{x_1\}.$
Notice that $K_0$ is a closed subspace of $X$
homeomorphic to $K$, while $K_1$ is an open
discrete subspace of $X$.

The following lemma maybe has been proved in somewhere.

\begin{lemma}\label{lem:duplicate}
Let $K$ be an infinite compact Hausdorff space
and let $X=\AD(K)$.
Then the following assertions hold:
\begin{enumerate}[label=\textup{(\roman*)}]
    \item $X$ is compact and Hausdorff;
    \item $d(X)=|K|$;
    \item if $K$ contains no non-trivial convergent
    sequences, then neither does $X$.
\end{enumerate}
\end{lemma}

\begin{proof}
The proofs of (i) and (iii) are obvious. It suffices to prove (iii).

Indeed, consider the natural projection
$\pi\colon X\longrightarrow K,
\pi(x_i)=x$ for any $x_{i}\in X$, where $i\in\{0, 1\}$.
Then the mapping $\pi$ is continuous and every fiber
of $\pi$ consists of exactly two points.

Suppose that a sequence $(z_n)_{n\in\N}$ in $X$
converges to $z\in X$.
Then
$\pi(z_n)\longrightarrow\pi(z)$ as $n\rightarrow\infty$.
If $K$ contains no non-trivial convergent sequences,
there exists $n_0\in\N$ such that
$\pi(z_n)=\pi(z)$
whenever $n\geq n_0$.
Thus $(z_n)$ is eventually contained in the finite
subspace
$\pi^{-1}(\pi(z)).$ Since $X$ is Hausdorff, this finite subspace is
discrete.
Therefore $(z_n)_{n\in\N}$ is eventually equal to $z$.
\end{proof}

We next give two elementary facts concerning free
Abelian topological groups.

\begin{lemma}\label{lem:augmentation}
For every space $X$, there exists a continuous
homomorphism
$\eps\colon A(X)\longrightarrow\Z$
such that
$\eps(x)=1\ \text{for every }x\in X,$
where $\Z$ is endowed with the discrete topology.
In particular, for each $k\in\Z$, the set
$H_k=\eps^{-1}(\{k\})$
is clopen in $A(X)$.
\end{lemma}

\begin{proof}
Consider the constant continuous mapping
$f\colon X\longrightarrow\Z,
\qquad
f(x)=1.$ Then the universal property of $A(X)$ yields a unique
continuous homomorphic extension
$\eps\colon A(X)\longrightarrow\Z.$
Explicitly,
$\eps\left(\sum_{i=1}^{m}n_i x_i\right)
=
\sum_{i=1}^{m}n_i.$
Moreover, since $\Z$ is discrete, each fiber of $\eps$ is
clopen in $A(X)$.
\end{proof}

The homomorphism $\eps$ in Lemma~\ref{lem:augmentation} will be referred to as the
\emph{augmentation homomorphism}.

\begin{lemma}\cite[Lemma 3.1]{Lin2026}\label{lem:support}
Let $X$ be a space and let $M\subseteq A(X)$ satisfy
$\cl{\gen{M}}=A(X).$
Then
$\bigcup_{g\in M}\supp(g)$
is dense in $X$.
\end{lemma}

For a discrete space $D$, we denote its one-point
compactification by $\alpha D$. The following lemma plays an important role
in the proof of Theorem~\ref{thm:main}.

\begin{lemma}\label{lem:difference}
Let $K$ be an infinite compact Hausdorff space
and let
$X=\AD(K).$

For each $x\in K$, put
$u_x=x_1-x_0\in A(X)$
and define
$D=\{u_x:x\in K\}.$

Then the following assertions hold:
\begin{enumerate}[label=\textup{(\roman*)}]
    \item $D\subseteq A_2(X)\setminus\{0\}$
    and $|D|=|K|$;
    \item for every neighborhood $W$ of $0$
    in $A(X)$, the set $D\setminus W$ is finite;
    \item $D$ is discrete in $A(X)$;
    \item $D\cup\{0\}$ is compact and is
    homeomorphic to the one-point compactification
    of a discrete space of cardinality $|K|$.
\end{enumerate}
\end{lemma}

\begin{proof}
Since $A(X)$ is algebraically the free Abelian group
with basis $X$, we have
$x_1-x_0\neq0$
for every $x\in K$.
Moreover, whenever $x, y\in K$ are distinct,
the uniqueness of reduced representations implies
$x_1-x_0\neq y_1-y_0.$
Thus the mapping
$x\longmapsto u_x$
is injective and every $u_x$ has reduced length two.
This proves \textup{(i)}.

To prove \textup{(ii)}, let $W$ be an open
neighborhood of $0$ in $A(X)$.
Consider the continuous mapping
$\delta\colon X\times X\longrightarrow A(X),
\delta(s,t)=s-t.$
For every $x\in K$, we have
$\delta(x_0,x_0)=0\in W.$
Now, by continuity, there exists an open neighborhood
$V_x$ of $x_0$ in $X$ such that
\begin{equation}\label{eq:small-difference}
V_x-V_x\subseteq W.
\end{equation}
Then choose an open neighborhood $U_x$ of $x$ in $K$
satisfying
\begin{equation}\label{eq:basic-neighborhood}
N(x,U_x)\subseteq V_x.
\end{equation}
Clearly, the family
$\{U_x:x\in K\}$
is an open cover of $K$.
By compactness, there exists a finite set
$F\subseteq K$ such that
\begin{equation}\label{eq:finite-cover}
K=\bigcup_{x\in F}U_x.
\end{equation}

We claim that
\begin{equation}\label{eq:cofinite}
u_y\in W
\qquad\text{for every }y\in K\setminus F.
\end{equation}

Indeed, fix $y\in K\setminus F$.
By~\eqref{eq:finite-cover}, there exists $x\in F$
such that $y\in U_x$.
Since $y\neq x$, both points $y_0$ and $y_1$
belong to $N(x,U_x)$.
It follows from~\eqref{eq:basic-neighborhood}
and~\eqref{eq:small-difference} that
$u_y=y_1-y_0
\in V_x-V_x
\subseteq W.$
This proves~\eqref{eq:cofinite}.
Consequently,
$D\setminus W
\subseteq
\{u_x:x\in F\},$
which is finite.

We now prove \textup{(iii)}.
Fix $u_x\in D$.
Since $A(X)$ is Hausdorff and $u_x\neq0$,
there exist disjoint open sets $O$ and $W$
containing $u_x$ and $0$, respectively.
By \textup{(ii)}, the set $D\setminus W$ is finite.
Hence $O\cap D\subseteq D\setminus W$
is finite. Removing from $O$ all the points of $O\cap D$
other than $u_x$, we obtain an open neighborhood
$O'$ of $u_x$ satisfying
$O'\cap D=\{u_x\}.$
Therefore $D$ is discrete.

Finally, let $\mathcal V$ be an open cover of
$D\cup\{0\}$.
We can choose $V\in\mathcal V$ containing $0$.
By \textup{(ii)}, the complement
$(D\cup\{0\})\setminus V$
is finite. Thus finitely many additional members of
$\mathcal V$ cover the remaining points, hence $D\cup\{0\}$ is compact.
Since $D$ is discrete and every neighborhood of
$0$ in $D\cup\{0\}$ has finite complement,
the topology of $D\cup\{0\}$ coincides with the
topology of the one-point compactification of $D$.
This proves \textup{(iv)}.
\end{proof}

\begin{corollary}\label{cor:sequences}
Let $K$ be an infinite compact Hausdorff space
and $X=\AD(K)$.
For every sequence $(x_n)_{n\in\N}$ of pairwise
distinct points of $K$, one has
$(x_n,1)-(x_n,0)\longrightarrow0$
in $A_2(X)$.
\end{corollary}

\begin{proof}
Let $W$ be a neighborhood of $0$ in $A(X)$.
By Lemma~\ref{lem:difference}, the set
$\{x\in K:x_1-x_0\notin W\}$
is finite. Since the points $x_n$ are pairwise distinct,
only finitely many terms of the sequence
$\big((x_n,1)-(x_n,0)\big)_{n\in\N}$
can lie outside $W$.
\end{proof}

\begin{remark}\label{rem:sequence}
Lemma~\ref{lem:difference} does not require
separability of $K$. In particular, if $K$ contains no non-trivial
convergent sequences, then neither does $\AD(K)$,
whereas $A_2(\AD(K))$ contains a non-trivial
convergent sequence.
More precisely, $A_2(\AD(K))$ contains a copy of
the one-point compactification of a discrete space
of cardinality $|K|$.
\end{remark}

\section{Suitable sets over Alexandroff duplicates}

In this section, we shall give a proof of Theorem~\ref{thm:main}. We first give an elementary construction which
allows us to recover a countable family of free
generators from a closed discrete subset of a free
Abelian topological group.

\begin{lemma}\label{lem:countable}
Let $X$ be a nonempty space and let $C$ be a
countable subset of $X$.
Then there exists a countable closed discrete
subset $B$ of $A(X)$ such that
$C\subseteq\gen{B}$
and
$B\cap\ker\eps=\varnothing,$
where $\eps$ is the augmentation homomorphism.
\end{lemma}

\begin{proof}
Fix $a\in X$. If $C=\varnothing$, take $B=\{a\}$.
Otherwise, choose a sequence $(c_n)_{n\geq1}$
whose range is $C$. Repetitions are allowed when $C$ is finite.
For every $n\geq1$, put
$b_n=c_n+na$
and define
$B=\{a\}\cup\{b_n:n\geq1\}.$
Since
$\eps(a)=1$
and $\eps(b_n)=n+1,$ the restriction of $\eps$ to $B$ is injective.
Consequently, $|B\cap H_k|\leq1$
for every $k\in\Z$, where
$H_k=\eps^{-1}(\{k\}).$
By Lemma~\ref{lem:augmentation}, each $H_k$
is clopen in $A(X)$.
It follows that $B$ is discrete.

To establish closedness, let $g\in A(X)\setminus B$
and put $k=\eps(g)$. The set
$H_k\setminus(B\cap H_k)$
is an open neighborhood of $g$ disjoint from $B$,
because $B\cap H_k$ is finite.
Thus $B$ is closed in $A(X)$.

Furthermore, all elements of $B$ have strictly
positive augmentation, so that
$B\cap\ker\eps=\varnothing.$
Finally, for every $n\geq1$, we have
$c_n=b_n-na\in\gen{B}.$
Hence $C\subseteq\gen{B}$.
\end{proof}

Now, we can establish the first part
of Theorem~\ref{thm:main}.

\begin{theorem}\label{thm:suitable}
If $K$ is a separable compact Hausdorff space,
then $A(\AD(K))\in\sS.$
\end{theorem}

\begin{proof}
For finite $K$, the assertion is immediate,
since $\AD(K)$ itself is a finite suitable set
for its free Abelian topological group.
The empty case is also immediate.

Suppose that $K$ is infinite and put
$X=\AD(K).$ By the separability of $K$, we can choose a countable dense subset
$C=\{c_n:n\geq1\}$
of $K$ and let
$C_0=\{(c_n,0):n\geq1\}.$
Then $C_0$ is dense in $K_0$.
By Lemma~\ref{lem:countable}, there exists a
countable closed discrete subset $B$ of $A(X)$
such that
\begin{equation}\label{eq:C0}
C_0\subseteq\gen{B}
\end{equation}
and
\begin{equation}\label{eq:B-kernel}
B\cap\ker\eps=\varnothing.
\end{equation}
For every $x\in K$, let
$u_x=x_1-x_0$
and put
$D=\{u_x:x\in K\}.$
By Lemma~\ref{lem:difference}, the set $D$
is discrete and $D\cup\{0\}$ is compact.

We claim that
$S=B\cup D$
is a suitable set for $A(X)$.

First, for every $x\in K$, one has
$\eps(u_x)=\eps(x_1)-\eps(x_0)=0.$
Hence
\begin{equation}\label{eq:D-kernel}
D\subseteq\ker\eps.
\end{equation}
Since $\ker\eps$ is clopen,
relations~\eqref{eq:B-kernel}
and~\eqref{eq:D-kernel} show that $B$ and $D$
are contained in disjoint clopen subsets of $A(X)$.
As both $B$ and $D$ are discrete, their union
$S$ is discrete.

Second, we have
$S\cup\{0\}=B\cup(D\cup\{0\}).$
The set $B$ is closed by construction, whereas
$D\cup\{0\}$ is compact and hence closed in $A(X)$.
Therefore $S\cup\{0\}$ is closed.

It remains to show that $\gen{S}$ is dense in $A(X)$.
Put
$L=\cl{\gen{S}}.$
The set $L$ is a closed subgroup of $A(X)$.
By~\eqref{eq:C0},
$C_0\subseteq\gen{B}
\subseteq\gen{S}
\subseteq L.$
Since $C_0$ is dense in $K_0$ and $L$ is closed,
we obtain
\begin{equation}\label{eq:lower}
K_0\subseteq L.
\end{equation}
Now let $x\in K$ be arbitrary.
By~\eqref{eq:lower}, $x_0\in L$.
Furthermore, $x_1-x_0=u_x\in D\subseteq L.$
Since $L$ is a subgroup, we have
$x_1=x_0+(x_1-x_0)\in L.$
It follows that
$K_1\subseteq L.$
Consequently,
$X=K_0\cup K_1\subseteq L.$
The canonical copy of $X$ algebraically generates
$A(X)$. Therefore,
$A(X)=\gen{X}\subseteq L\subseteq A(X).$
Hence
$\cl{\gen{S}}=A(X).$

Thus $S$ is a suitable set for $A(X)$.
\end{proof}

The next proposition distinguishes suitable sets
from closed suitable sets in free Abelian topological
groups over compact spaces.

\begin{proposition}\label{prop:closed}
Let $X$ be a compact Hausdorff space.
Then the following conditions are equivalent:
\begin{enumerate}[label=\textup{(\roman*)}]
    \item $X$ is separable;
    \item $A(X)$ admits a countable closed
    suitable set;
    \item $A(X)\in\sSc$.
\end{enumerate}
\end{proposition}

\begin{proof}
The assertion is trivial if $X=\varnothing$.
Assume that $X$ is nonempty.

Clearly, we have \textup{(ii)}$\Rightarrow$\textup{(iii)}, hence it suffice to prove \textup{(i)}$\Rightarrow$\textup{(ii)} and \textup{(iii)}$\Rightarrow$\textup{(i)}.

\noindent
\textup{(i)}$\Rightarrow$\textup{(ii)}.
Let $C$ be a countable dense subset of $X$.
By Lemma~\ref{lem:countable}, there exists a
countable closed discrete subset $B$ of $A(X)$
such that $C\subseteq\gen{B}.$
Since $\cl{\gen{B}}$ is a closed subgroup
containing $C$, it contains $X$.
It follows that
$A(X)=\gen{X}\subseteq\cl{\gen{B}}.$
Thus $B$ is a countable closed suitable set
for $A(X)$.

\medskip

\noindent
\textup{(iii)}$\Rightarrow$\textup{(i)}.
Let $S$ be a closed suitable set for $A(X)$.
For every $n\geq1$, it is obvious that the subspace $A_n(X)$
is compact.
Since $S$ is closed and discrete in $A(X)$,
the intersection
$S\cap A_n(X)$
is compact and discrete.
It must therefore be finite.
As
$A(X)=\bigcup_{n\geq1}A_n(X),$
we obtain $S=\bigcup_{n\geq1}(S\cap A_n(X)).$
Hence $S$ is countable.
By Lemma~\ref{lem:support}, the set
$E=\bigcup_{g\in S}\supp(g)$
is dense in $X$.
Every element of $A(X)$ has finite support. Consequently, $E$ is countable.
Thus $X$ is separable.
\end{proof}

Now we can give a proof of Theorem~\ref{thm:main} as follows.

\begin{proof}[Proof of Theorem~\ref{thm:main}]
The first assertion follows from
Theorem~\ref{thm:suitable}.

Suppose that $K$ is uncountable.
By Lemma~\ref{lem:duplicate},
$d(\AD(K))=|K|>\aleph_0.$
Thus $\AD(K)$ is non-separable.
Proposition~\ref{prop:closed} implies that
$A(\AD(K))\notin\sSc.$
Combining this with Theorem~\ref{thm:suitable},
we conclude that
$A(\AD(K))\in\sS\setminus\sSc.$
\end{proof}

\section{The counterexample}

In this section, we shall give a proof of Theorem~\ref{thm:counterexample}. First, we recall a well-known lemma, which can be found in
\cite{Engelking, Walker}.

\begin{lemma}\label{lem:betaN}
The Stone--\v{C}ech compactification $\beta\N$
of the discrete space of natural numbers is
an uncountable separable compact Hausdorff space
without non-trivial convergent sequences.
\end{lemma}

We can now establish the counterexample announced
in the introduction.

\begin{proof}[Proof of Theorem~\ref{thm:counterexample}]
Let
$K=\beta\N$
and put
$X=\AD(K).$
By Lemma~\ref{lem:betaN}, the space $K$ is
an uncountable separable compact Hausdorff
space containing no non-trivial convergent
sequences.
Applying Lemma~\ref{lem:duplicate}, we conclude
that $X$ is a compact Hausdorff space satisfying
$d(X)=|K|>\aleph_0.$
In particular, $X$ is non-separable.
Furthermore, since $K$ contains no non-trivial
convergent sequences, the same is true of $X$.
On the other hand, $K$ is separable.
It follows from Theorem~\ref{thm:main} that
$A(X)=A(\AD(K))\in\sS.$
Since $X$ is a non-separable compact space,
Proposition~\ref{prop:closed} implies that
$A(X)\notin\sSc.$
Consequently,
$A(X)\in\sS\setminus\sSc.$

This completes the proof.
\end{proof}

We therefore obtain the following negative answer
to Problem~\ref{prob:main}.

\begin{corollary}\label{cor:negative}
It is not true that
$A(X)\notin\sS$
for every non-separable compact Hausdorff space
$X$ without non-trivial convergent sequences.
\end{corollary}

The preceding argument provides a more general
method of constructing counterexamples.

\begin{corollary}\label{cor:general-counterexample}
Let $K$ be an uncountable separable compact
Hausdorff space without non-trivial convergent
sequences.

Then the Alexandroff duplicate $X=\AD(K)$
satisfies the following conditions:
\begin{enumerate}[label=\textup{(\roman*)}]
    \item $X$ is compact and Hausdorff;
    \item $d(X)=|K|>\aleph_0$;
    \item $X$ contains no non-trivial convergent
    sequences;
    \item $A(X)\in\sS\setminus\sSc$.
\end{enumerate}
\end{corollary}

\begin{proof}
The statements \textup{(i)}--\textup{(iii)}
follow from Lemma~\ref{lem:duplicate}.
The statement \textup{(iv)} follows from
Theorem~\ref{thm:main}.
\end{proof}

\begin{remark}For completeness, we give an explicit description
of a suitable set for
$A(\AD(\beta\N)).$
Let $X=\AD(\beta\N)$
and identify $\N$ with the set of positive
integers.
Fix
$a=(1,0)\in X.$ Then
put
$D=
\{(p,1)-(p,0):p\in\beta\N\}$
and
$B=
\{a\}\cup
\{(n,0)+na:n\geq1\}.$
Then
\begin{equation}\label{eq:explicit-suitable}
\begin{aligned}
S={}&
\{(p,1)-(p,0):p\in\beta\N\}\cup\{(1,0)\}
\cup
\{(n,0)+n(1,0):n\geq1\}
\end{aligned}
\end{equation}
is a suitable set for $A(X)$.

Indeed, by Lemma~\ref{lem:difference}, $D$ is
discrete and $D\cup\{0\}$ is compact.
By Lemma~\ref{lem:countable} and its proof,
$B$ is closed and discrete.
Moreover,
$D\subseteq\ker\eps$
and
$B\cap\ker\eps=\varnothing.$
Since $\ker\eps$ is clopen, $S=B\cup D$ is
discrete.
Furthermore,
$S\cup\{0\}=B\cup(D\cup\{0\})$
is closed.
For every positive integer $n$, we have
$(n,0)=\big((n,0)+na\big)-na
\in\gen{S}.$
Hence
$\N\times\{0\}\subseteq\gen{S}.$
Since $\N$ is dense in $\beta\N$, we obtain
$\beta\N\times\{0\}
\subseteq\cl{\gen{S}}.$
For every $p\in\beta\N$, the identity
$(p,1)
=
(p,0)+\big((p,1)-(p,0)\big)$
now yields
$(p,1)\in\cl{\gen{S}}.$
Thus
$X\subseteq\cl{\gen{S}}.$
Since $X$ algebraically generates $A(X)$,
we conclude that
$\cl{\gen{S}}=A(X).$
Notice that $S$ itself is not closed, because
$0\in\cl{D}\setminus D
\subseteq\cl{S}\setminus S.$
Nevertheless, $S\cup\{0\}$ is closed, as required
in the definition of a suitable set.
\end{remark}

\section{Further consequences}

The construction in Section 3 also provides information
about the cardinality of suitable sets and the
sequential structure of the second level of a
free Abelian topological group. In this section, we shall discuss some further consequences about suitable sets in free Abelian topological groups.

\subsection{The cardinality of suitable sets}

For a topological group $G\in\sS$, define
$s_{\mathrm{su}}(G)
=
\min\{|S|:S\text{ is a suitable set for }G\}.$

We begin with a general lower bound.

\begin{proposition}\label{prop:cardinal-lower}
Let $X$ be a space and let $M$ be an infinite
subset of $A(X)$ such that
$\cl{\gen{M}}=A(X).$
Then
$d(X)\leq|M|.$
\end{proposition}

\begin{proof}
By Lemma~\ref{lem:support}, the set
$E=\bigcup_{g\in M}\supp(g)$
is dense in $X$.
Every element of $A(X)$ has finite support.
Therefore,
$|E|\leq|M|\cdot\aleph_0.$
Since $M$ is infinite,
$|M|\cdot\aleph_0=|M|.$
Consequently,
$d(X)\leq|E|\leq|M|.$
\end{proof}

\begin{theorem}\label{thm:minimal-cardinality}
Let $K$ be an infinite separable compact Hausdorff
space and let
$X=\AD(K).$
Then
$s_{\mathrm{su}}(A(X))
=
d(X)
=
|K|.$
\end{theorem}

\begin{proof}
By Lemma~\ref{lem:duplicate},
$d(X)=|K|.$
Let $T$ be an arbitrary suitable set for $A(X)$.
We first observe that $T$ must be infinite.
Indeed, if $T$ were finite, then
$\bigcup_{g\in T}\supp(g)$
would be a finite dense subset of $X$ by
Lemma~\ref{lem:support}.
Since $X$ is an infinite Hausdorff space, this
is impossible.
Consequently, Proposition~\ref{prop:cardinal-lower}
applies and gives
$|K|=d(X)\leq|T|.$
Hence
$s_{\mathrm{su}}(A(X))\geq|K|.$

Conversely, the suitable set constructed in the
proof of Theorem~\ref{thm:suitable} has the form
$S=B\cup D,$
where $B$ is countable and
$D=\{x_1-x_0:x\in K\}.$
By Lemma~\ref{lem:difference},
$|D|=|K|.$
Therefore,
$|S|\leq\aleph_0+|K|=|K|.$
It follows that
$s_{\mathrm{su}}(A(X))\leq|K|.$

Combining the two inequalities, we obtain
$s_{\mathrm{su}}(A(X))=|K|=d(X).$
\end{proof}

Recall that
$\mathfrak c=2^{\aleph_0}$
and that the classical cardinality formula for
the Stone--\v{C}ech compactification of $\N$ is
$|\beta\N|=2^{\mathfrak c}.$
See, for example,~\cite{Walker}.

\begin{corollary}\label{cor:beta-cardinality}
Let
$X=\AD(\beta\N).$
Then
$s_{\mathrm{su}}(A(X))
=
d(X)
=
|X|
=
2^{\mathfrak c}.$
In particular, every suitable set for $A(X)$
has cardinality $2^{\mathfrak c}$.
\end{corollary}

\begin{proof}
By Theorem~\ref{thm:minimal-cardinality},
$s_{\mathrm{su}}(A(X))
=
d(X)
=
|\beta\N|
=
2^{\mathfrak c}.$
Moreover, since $A(X)$ consists of finite formal
integer combinations of elements of $X$ and
$X$ is infinite, we have
$|A(X)|=|X|=2^{\mathfrak c}.$
Thus every suitable set $S$ for $A(X)$ satisfies
$2^{\mathfrak c}
\leq|S|
\leq|A(X)|
=
2^{\mathfrak c}.$
Hence $|S|=2^{\mathfrak c}$.
\end{proof}

\subsection{Convergent sequences in the second level}

The example constructed in Section 3 also shows that the
absence of non-trivial convergent sequences in a
compact space need not be inherited by the second
level of its free Abelian topological group.

\begin{proposition}\label{prop:second-level}
Let $K$ be an infinite compact Hausdorff space
without non-trivial convergent sequences, and put
$X=\AD(K).$
Then $X$ contains no non-trivial convergent
sequences, whereas $A_2(X)$ contains a compact
subspace homeomorphic to the one-point
compactification of a discrete space of cardinality
$|K|$.
\end{proposition}

\begin{proof}
By Lemma~\ref{lem:duplicate}, $X$ contains no
non-trivial convergent sequences.
On the other hand, by
Lemma~\ref{lem:difference}, the set
$P=
\{0\}\cup
\{x_1-x_0:x\in K\}$
is a compact subspace of $A_2(X)$ homeomorphic
to the one-point compactification of a discrete
space of cardinality $|K|$.
\end{proof}

\begin{corollary}\label{cor:second-beta}
There exists a non-separable compact Hausdorff
space $X$ without non-trivial convergent sequences
such that $A_2(X)$ contains a copy of the one-point
compactification of a discrete space of cardinality
$2^{\mathfrak c}$.
\end{corollary}

\begin{proof}
Apply Proposition~\ref{prop:second-level} to
$K=\beta\N$.
\end{proof}

\subsection{An obstruction to the existence of
suitable sets}

The following observation clarifies why the absence
of non-trivial convergent sequences in $X$ alone
is insufficient to exclude the existence of a
suitable set in $A(X)$.

\begin{proposition}\label{prop:obstruction}
Let $X$ be a compact Hausdorff space.
Suppose that $A_n(X)$ contains no non-trivial
convergent sequences for every positive integer $n$.
If $A(X)\in\sS$, then $X$ is separable.
\end{proposition}

\begin{proof}
Let $S$ be a suitable set for $A(X)$.
Removing $0$ from $S$, if necessary, we may assume
that $0\notin S$.
For every positive integer $n$, put
$S_n=S\cap A_n(X)$
and
$P_n=S_n\cup\{0\}.$
Since $S\cup\{0\}$ is closed in $A(X)$ and
$A_n(X)$ is compact, the set
$P_n=(S\cup\{0\})\cap A_n(X)$
is compact.
We claim that $S_n$ is finite.

Suppose that $S_n$
is infinite.
Since $S$ is a discrete subspace, every point of $S_n$
is isolated in $P_n$.
Let $W$ be an arbitrary open neighborhood of $0$
in $P_n$.
Then $P_n\setminus W$ is a compact subspace of
the discrete space $S_n$.
Consequently, $P_n\setminus W$ is finite.
Choose a sequence $(s_k)_{k\geq1}$ of pairwise
distinct points of $S_n$.
For every neighborhood $W$ of $0$ in $P_n$,
only finitely many terms of this sequence lie
outside $W$.
Therefore,
$s_k\longrightarrow0$ as $k\rightarrow\infty$.
This is a non-trivial convergent sequence in
$A_n(X)$, contrary to the assumption.
Thus $S_n$ is finite for every $n\geq1$.
Since
$S=\bigcup_{n\geq1}S_n,$
the set $S$ is countable.
By Lemma~\ref{lem:support}, the set
$\bigcup_{g\in S}\supp(g)$
is a countable dense subset of $X$.

Therefore $X$ is separable.
\end{proof}

\begin{corollary}\label{cor:obstruction}
Let $X$ be a non-separable compact Hausdorff space.
If $A(X)\in\sS$, then there exists a positive
integer $n$ such that $A_n(X)$ contains a
non-trivial sequence converging to the identity.
\end{corollary}

\begin{proof}
The conclusion follows from the proof of
Proposition~\ref{prop:obstruction}.
\end{proof}

In fact, the same argument gives a stronger
necessary condition.

\begin{theorem}\label{thm:necessary-compact}
Let $X$ be a compact Hausdorff space and let $S$
be a suitable set for $A(X)$ such that $0\notin S$.
Then, for every positive integer $n$, the subspace
$P_n=\{0\}\cup(S\cap A_n(X))$
is compact.
Moreover, if $S\cap A_n(X)$ is infinite, then
$P_n$ is homeomorphic to the one-point
compactification of the discrete space
$S\cap A_n(X)$.
\end{theorem}

\begin{proof}
Since $S\cup\{0\}$ is closed in $A(X)$ and
$A_n(X)$ is compact, $P_n$ is compact.
Put
$T_n=S\cap A_n(X).$
Every point of $T_n$ is isolated in $P_n$,
because $S$ is discrete and $0\notin S$.
Let $W$ be an open neighborhood of $0$ in $P_n$.
Then $P_n\setminus W$ is a compact subset of
the discrete space $T_n$, and hence is finite.
Conversely, if $F$ is a finite subset of $T_n$,
then $P_n\setminus F$
is an open neighborhood of $0$ in $P_n$.

Therefore, whenever $T_n$ is infinite, the
neighborhoods of $0$ in $P_n$ are precisely
the sets containing $0$ whose complements
in $P_n$ are finite.
It follows that $P_n$ is homeomorphic to the
one-point compactification of $T_n$.
\end{proof}

\begin{corollary}\label{cor:uncountable-compact}
Let $X$ be a non-separable compact Hausdorff space.
If $A(X)\in\sS$, then for some positive integer
$n$, the space $A_n(X)$ contains a compact
subspace homeomorphic to the one-point
compactification of an uncountable discrete space.
\end{corollary}

\begin{proof}
Let $S$ be a suitable set for $A(X)$.
We may assume that $0\notin S$.
By Lemma~\ref{lem:support}, $S$ cannot be
countable, since $X$ is non-separable.
As
$S=\bigcup_{n\geq1}(S\cap A_n(X)),$
there exists a positive integer $n$ such that
$S\cap A_n(X)$ is uncountable.
The conclusion now follows from
Theorem~\ref{thm:necessary-compact}.
\end{proof}

\end{document}